\documentclass[11pt,reqno]{amsart}

\usepackage[T1]{fontenc}
\usepackage[utf8]{inputenc}
\usepackage{mathpazo}
\usepackage[scaled=.95]{helvet}
\usepackage{microtype}
\usepackage[margin=1.10in]{geometry}
\usepackage{amsmath,amssymb,mathtools,mathrsfs}
\usepackage{xcolor}
\usepackage{enumitem}
\usepackage{hyperref}
\usepackage[nameinlink,noabbrev]{cleveref}

\hypersetup{
  colorlinks=true,
  linkcolor=blue!55!black,
  citecolor=blue!55!black,
  urlcolor=blue!55!black,
  pdfauthor={Seunghyun Kim},
  pdftitle={Singular solutions of fully nonlinear uniformly elliptic equations: four dimensions suffice},
  pdfkeywords={Fully nonlinear uniformly elliptic equations, viscosity solutions, interior regularity, singular solutions, Hopf map}
}

\numberwithin{equation}{section}
\theoremstyle{plain}
\newtheorem{theorem}{Theorem}[section]
\newtheorem{proposition}[theorem]{Proposition}
\newtheorem{lemma}[theorem]{Lemma}

\theoremstyle{definition}

\theoremstyle{remark}
\newtheorem{remark}[theorem]{Remark}

\crefname{hypothesis}{hypothesis}{hypotheses}
\Crefname{hypothesis}{Hypothesis}{Hypotheses}

\newcommand{\R}{\mathbb R}

\newcommand{\norm}[1]{\left\lVert #1\right\rVert}
\newcommand{\abs}[1]{\left\lvert #1\right\rvert}

\newcommand{\diver}{\operatorname{div}}

\newcommand{\Ccal}{\mathcal C}

\setlist[enumerate]{leftmargin=2.2em,itemsep=4pt,topsep=4pt}

\setlist[itemize]{leftmargin=2em,itemsep=3pt,topsep=4pt}

\newcommand{\C}{\mathbb C}
\newcommand{\Sym}{\mathcal S^4}
\newcommand{\M}{\mathcal M}
\newcommand{\RP}{\mathbb{RP}^3}
\newcommand{\cone}{\mathcal N}
\newcommand{\Bcal}{\mathcal B}
\newcommand{\pos}{\lambda_{\cone}}
\newcommand{\ov}{\overline}
\newcommand{\LW}{\mathcal L_W}
\DeclareMathOperator{\tr}{tr}
\DeclareMathOperator{\dist}{dist}
\DeclareMathOperator{\loc}{loc}
\DeclareMathOperator{\Rea}{Re}
\DeclareMathOperator{\Ima}{Im}

\title[Singular solutions: four dimensions suffice]{Singular solutions for fully nonlinear  elliptic PDE:\\ four dimensions suffice}

\newcommand{\kaust}{Applied Mathematics and Computational Sciences (AMCS), Computer, Electrical and Mathematical Sciences and Engineering Division (CEMSE), King Abdullah University of Science and Technology (KAUST), Thuwal, 23955-6900, Kingdom of Saudi Arabia}

\author[S. Kim]{Seunghyun Kim}
\address{\kaust}
\email{seung.kim@kaust.edu.sa}

\date{}


\begin{document}

\begin{abstract}
This note presents two constructions of entire viscosity solutions of fully nonlinear uniformly elliptic
equations in $\R^4$ with smooth operators. The first is real analytic away from the
origin, where its Hessian blows up logarithmically. Its gradient is locally H\"older
continuous of every order less than one. The second has a globally Lipschitz gradient
and fails to be twice differentiable at the origin. In both cases, a perturbation of
the solution allows us to take the operator to be a rational function without real poles. The main step is an estimate for differences of Hessians on the zero set of a quadratic
form. For our first choice of the angular part, the estimate fails along four fibers of
the Hopf map. Rescaling near these fibers leads to a linear equation which suggests how
to correct the angular part.
\end{abstract}

\maketitle

\section{Introduction and main results}

This note concerns the failure of interior $C^2$ regularity for viscosity solutions of fully nonlinear, uniformly elliptic equations in four dimensions. The constructions presented below show that the gradient may even fail to be locally Lipschitz when the operator is real analytic.

We consider equations of the form
\begin{equation}\label{eq:main}
 F(D^2u)=0.
\end{equation}
We do not assume that $F$ is invariant under orthogonal conjugation.
We denote by $\Sym$ the space of real symmetric $4\times4$ matrices and recall that
$F:\Sym\to\R$ is uniformly elliptic if there exist $0<\lambda\leq\Lambda<\infty$ such that
\begin{equation}\label{eq:ellipticity}
 \lambda\tr N\leq F(M+N)-F(M)\leq\Lambda\tr N
 \qquad\text{for all }M,N\in\Sym,\quad N\geq0.
\end{equation}

In the plane, interior $C^{2,\alpha}$ regularity goes back to Nirenberg \cite{Nirenberg1953}.
In any dimension, the same conclusion holds if $F$ is convex or concave, by the
Evans--Krylov theorem \cite{Evans1982,Krylov1982}. In general, solutions are locally
$C^{1,\alpha}$ for some $\alpha\in(0,1)$, the celebrated Krylov-Safanov result (see \cite{CaffarelliCabre1995}). If $DF$ is uniformly
continuous, Armstrong, Silvestre, and Smart \cite{ArmstrongSilvestreSmart2012} proved
$C^{2,\alpha}$ regularity outside a closed set of Hausdorff dimension less than $n$.

Nadirashvili and Vl\u{a}du\c{t} \cite{NV2007} gave the first counterexample to classical regularity in
dimension twelve. In dimension five, Nadirashvili, Tkachev, and Vl\u{a}du\c{t}
\cite{NTV2012} used Cartan's isoparametric cubic to construct a $C^{1,1}$ solution which
is not twice differentiable at zero. For examples with unbounded Hessian, see
\cite{NV2011, NV2013five}, the latter also in dimension five. 
For recent work on singular sets and algebraic constructions of singular solutions, see Chu \cite{ChuSets,ChuMatrices,ChuJordan}.

The difficulty lies in the fact that, although we are free to choose the equation, once we select $u$ smooth away from the origin, all the Hessians $D^2u(x)$, $x\ne0$, must lie on the same level set of $F$. In particular, by \eqref{eq:ellipticity}, the difference of any two distinct such matrices must have eigenvalues of both signs. Taking $u$ homogeneous of degree two, as in \cite{NTV2012}, would reduce the problem to the unit sphere. In dimension four, however, Nadirashvili and Vl\u{a}du\c{t} \cite{NV2013four} proved that, for $F$ smooth and uniformly elliptic, any such solution
which is real analytic away from the origin is a quadratic polynomial. Could we lower the degree to $2-\delta$, with $0<\delta<1$? The gradient of a nontrivial
solution would have H\"older exponent at most $1-\delta$. If $F\in C^1$, Nadirashvili
and Yuan \cite{NY2006} proved that any such entire solution satisfies $DF(0):D^2u=0$
and hence vanishes. In $B_1$ the answer is affirmative, as we show in \Cref{rem:power}.

Letting the degree tend to two suggests a way around this difficulty. Indeed, for a
quadratic form $B$ and $x\ne0$,
\[
 B(x)\log|x|=\lim_{\delta\downarrow0}
 \frac{B(x)-|x|^{-\delta}B(x)}{\delta}.
\]
The first term in the numerator does not affect differences of Hessians. 

In fact, the logarithm is forced upon us if we allow $u(rx)/r^2$ to differ from $u(x)$
by a multiple $c(r)$ of a fixed nonzero quadratic form $B$. Dilating first by $r$ and
then by $s$, we obtain $c(rs)=c(r)+c(s)$. By continuity, $c(r)=a\log r$ for some
$a\in\R$. We are thus led to the scaling law
\begin{equation}\label{eq:scaling}
 u(rx)=r^2u(x)+ar^2B(x)\log r,\qquad r>0.
\end{equation}
Differentiating twice with respect to $x$ gives
\begin{equation}\label{eq:radial}
 D^2u(rx)=D^2u(x)+a\Bcal\log r,\qquad \Bcal\coloneqq D^2B.
\end{equation}
Thus, $D^2u(rx)[v,v]$ is independent of $r$ whenever $B(v)=0$. 
We exploit this observation by estimating Hessian differences in these directions.

\subsection{Main results}
We identify $\R^4$ with $\C^2$ by writing $x=(\xi,\eta)=(x_1+ix_2,x_3+ix_4)$ and put
$r=|x|$. All Hessians are taken with respect to the real variables. Let
\[
 Y_1=|\xi|^2-|\eta|^2,\qquad Y_2=2\Rea(\ov\xi\eta),\qquad
 B=2\Ima(\ov\xi\eta).
\]
Since $Y_1^2+Y_2^2+B^2=r^4$, we normalize these quadratic forms by $r^2$ and set
\[
 (y_1,y_2,z)=\frac1{r^2}(Y_1,Y_2,B),\qquad
 P=y_1^2-y_2^2,\qquad G=P^2+4z^2,\qquad x\ne0.
\]
Thus $y_1,y_2,z$, and consequently $P$ and $G$, are homogeneous of degree zero in $x$.
The restriction of $(y_1,y_2,z)$ to $\mathbb S^3$ is the Hopf map. For $0<a<1$, define
\begin{equation}\label{eq:profile}
 \Phi_a(x)\coloneqq r^2\left(\frac P4+
 \frac{(P-2z)G}{32}\frac{\log(a+G)}{\log a}\right).
\end{equation}
The function $\Phi_a$ is homogeneous of degree two in $x$.

\begin{theorem}\label{thm:log}
There exists $a_0\in(0,1)$ such that, for every $0<a<a_0$, there exists a uniformly
elliptic operator $F\in C^\infty(\Sym)$ with $F(0)=0$ for which the function
\begin{equation}\label{eq:solution}
 u_a(x)=
 \begin{cases}
  \Phi_a(x)+aB(x)\log|x|, & x\ne0,\\
  0, & x=0,
 \end{cases}
\end{equation}
is a viscosity solution of \eqref{eq:main} in $\R^4$.
Moreover, $u_a$ is real analytic in $\R^4\setminus\{0\}$ and
\[
 u_a\in C^{1,\alpha}_{\loc}(\R^4)\quad\text{for every }\alpha\in(0,1),
 \qquad u_a\notin C^{1,1}(B_1).
\]
\end{theorem}

Our second example shows that a solution may have a Lipschitz gradient and yet fail to be twice differentiable.

\begin{theorem}\label{thm:periodic}
There exist a uniformly elliptic operator $F\in C^\infty(\Sym)$ with $F(0)=0$ and a viscosity
solution $v$ of \eqref{eq:main} in $\R^4$, smooth away from the origin, such that $Dv$ is
globally Lipschitz and $v$ is not twice differentiable at the origin.
\end{theorem}

In both examples we can take the operator to be real analytic if we allow a small
perturbation of the solution.

\begin{theorem}\label{thm:analytic}
For every $0<a<a_0$, there exist an even function $h\in C^\infty(\mathbb S^3)$ and a uniformly
elliptic rational operator $F:\Sym\to\R$ without real poles, with $F(0)=0$, such that
\[
 u(x)=
 \begin{cases}
  |x|^2h(x/|x|)+aB(x)\log|x|, & x\ne0,\\
  0, & x=0,
 \end{cases}
\]
is a viscosity solution of \eqref{eq:main} in $\R^4$. Moreover,
\[
 u\in C^{1,\alpha}_{\loc}(\R^4)\quad\text{for every }\alpha\in(0,1),
 \qquad u\notin C^{1,1}(B_\rho)\quad\text{for every }\rho>0.
\]
The operator in \Cref{thm:periodic} can also be chosen rational without real poles.
\end{theorem}

\subsection{The idea of the construction}\label{sec:idea}

The function $f(x)=B(x)\log|x|$ already has the desired singularity. Indeed, for
$\omega_\pm=(1,\pm i)/\sqrt2$, we have $f(r\omega_\pm)/r^2=\pm\log r$. Why, then, do
we need $\Phi_a$? A direct computation gives
\[
 D^2f(\omega_\pm)=\pm(I+2\omega_\pm\otimes\omega_\pm).
\]
One of these matrices is positive definite, and the other is negative definite. They
cannot belong to the same level set of a uniformly elliptic operator.

It is the angular part $\Phi_a$ that allows us to find one and the same equation for all
the Hessians of $u_a$. By \eqref{eq:radial}, the differences we have to consider are
\[
 D^2u_a(\omega)-D^2u_a(\omega')+t\Bcal,\qquad \omega,\omega'\in\mathbb S^3.
\]
However small $a>0$ may be, $t=a\log(r/r')$ ranges over the whole real line. This is why
we look for directions of both signs on the cone $\cone=\{B=0\}$. Our main estimate,
proved in \Cref{prop:estimate}, is
\[
 \max_{\substack{|v|=1\\ B(v)=0}}
 \big(D^2u_a(\omega)-D^2u_a(\omega')\big)[v,v]
 \geq ca^{3/2}\min\{|\omega-\omega'|,|\omega+\omega'|\}.
\]
Interchanging $\omega$ and $\omega'$ gives the other sign. The minimum accounts for the
evenness of $u_a$.

In choosing the angular part, we may disregard linear combinations of \(y_1,y_2,z\), since multiplication by \(r^2\) would yield a quadratic form, which plays no role in differences of Hessians. We are thus led to consider a quadratic expression in the Hopf variables and set
\[
 u_0(x)=\frac{r^2}4(y_1^2-y_2^2).
\]
The cone $\cone$ is the union of the planes $e^{i\psi}\R^2$. Averaging the restrictions
of $D^2u_0$ to two such orthogonal planes gives a matrix depending only on $(y_1,y_2)$.
If the two points on the disk are distinct, a simple inequality shows that the difference
of the averages has eigenvalues of opposite signs. If the points coincide, the part that
averages out distinguishes the two directions up to sign, except on four circles in
$\mathbb S^3$. These are the inverse images of the four zeros of $G$ on $\mathbb S^2$.

Near any one of these circles, we can choose coordinates so that the circle is given by
$\eta=0$, $|\xi|=1$. Write $w=\eta/\xi=p+iq$. In these coordinates the expansion of
$u_0-\Rea(\ov\xi\eta)$ in $\eta$ starts with $-2p|\eta|^2$. Replacing $\eta$ by $\rho\eta$
gives a term of order $\rho^3$, whereas $aB\log r$ contributes a term of order $a\rho$.
The two are comparable when $\rho=\sqrt a$. At this scale, dividing by $\rho^3$ and
letting $a$ tend to zero would give, without the correction in \eqref{eq:profile},
\[
 -2p|\eta|^2+B\log|\xi|.
\]

We would like the limit to solve a linear elliptic equation. Since both coordinate
planes lie in $\cone$, let us compute the two planar Laplacians. We have
\[
 \Delta_\xi(B\log|\xi|)=4q,\qquad
 \Delta_\eta(-2p|\eta|^2)=-16p.
\]
The other two Laplacians vanish. What prevents the cancellation is that we have a $p$
where we would like to have a $q$. Indeed,
\[
     W=-2q|\eta|^2+B\log|\xi| \qquad\Longrightarrow\qquad 4\Delta_\xi W+\Delta_\eta W=0.
\]
If a difference of Hessians of $W$ is nonnegative on $\cone$, both planar traces must
vanish. On each $e^{i\psi}\R^2$ we then have a nonnegative matrix with zero diagonal,
hence the zero matrix.

We thus need to add $2(p-q)|\eta|^2$ to the cubic term. This explains the factor $1/32$
in \eqref{eq:profile}. Since $(P,2z)=4(p,q)+O(|w|^3)$ in these coordinates,
the cubic term of $r^2(P-2z)G/32$ is precisely
\[
    \frac{|\xi|^2}{32}\,4(p-q)\,16(p^2+q^2)=2(p-q)|\eta|^2.
\]

It remains to make the correction disappear away from the four circles. Why use a second logarithm? A cutoff depending on $G/a$ would still be present in the limiting equation, since $G(\xi,\sqrt a\,\eta)/a\to16|w|^2$. On the other hand, $\log(a+G)/\log a$ tends to one for $G=O(a)$ and to zero for fixed $G>0$. At intermediate scales, after passing to a subsequence, the cubic term involves $(1-\ell)p+\ell q$ for a \emph{constant} $\ell\in[0,1]$. When $\rho/\sqrt a\to\infty$, the term involving $B\log|\xi|$ disappears and the limit is harmonic in $\xi$.
This time we can only conclude that the first row of the difference vanishes on every
plane $e^{i\psi}\R^2$. As we show in \Cref{prop:model}, this suffices to recover the point
up to scale and sign, unless both points lie on $\eta=0$. We avoid this last possibility
by taking $\rho=\max\{\sqrt a,|w_1|,|w_2|\}$ for the two points under consideration.

Let $\pi$ be the orthogonal projection onto $\operatorname{span}\{I,\Bcal\}^\perp$. Since $\tr\Bcal=0$, the operator
\[
    F(M)=\tfrac14\tr M+g(\pi M)
\]
is unchanged when we add a multiple of $\Bcal$ to $M$. We need only prescribe
$g(\pi H)=-\tr H/4$ for $H=D^2u_a(\omega)$ and $g(0)=0$. The estimate above and a
symmetry of $u_a$ allow us to extend $g$ smoothly while preserving uniform ellipticity.

For the second example, $B$ is the derivative of $Y_1\cos\tau+B\sin\tau$ at $\tau=0$.
A slow rotation through an angle proportional to $\log r$ keeps the Hessian bounded,
while $v(r\omega)/r^2$ oscillates as $r\to0$ for a suitable direction $\omega$.

Finally, a rational approximation of $F$ need not vanish on the Hessians of our
solution. We recover the equation by perturbing $F$ and the angular part of the
solution together, using the implicit function theorem.

\section{Construction of the operator}\label{sec:operator}

Given a family of matrices, we aim to find a smooth uniformly elliptic operator which
vanishes on all of them. We follow the approach of Nadirashvili and Vl\u{a}du\c{t}
\cite[Section~2]{NV2007}. In view of \eqref{eq:radial}, we also require that adding any
matrix in a fixed space $W$ of trace-free matrices leaves the operator unchanged. We will
use $W=\R\Bcal$ for the logarithmic solution and $W=\{0\}$ for the periodic one.

We write $A:M=\tr(AM)$, $|M|^2=M:M$ and $M[v,v]=v^TMv$. Let
\[
     E=(\R I+W)^\perp,\qquad \LW(M)=\max\{A:M\mid A\geq0,\ \tr A=1,\ A\perp W\},
\]
and denote by $\pi$ the orthogonal projection onto $E$. We have
\begin{equation}\label{eq:support}
 \LW(M)=\tfrac14\tr M+\LW(\pi M),\qquad
 \tfrac14|X|\leq\LW(X)\leq |X|\quad(X\in E).
\end{equation}
Indeed, for the lower bound, take $A=(I+X/|X|)/4$ if $X\ne0$.

\begin{proposition}\label[proposition]{prop:operator}
Let $\M$ be a compact smooth manifold without boundary, with a distance $d$ locally comparable
to the Euclidean distance in charts. Suppose $H:\M\to\Sym$ is smooth and, for some
$b>0$,
\begin{equation}\label{eq:criterion}
 \LW(H(p)-H(q))\geq b\,d(p,q),\qquad
 \LW(\pm H(p))>0\qquad(p,q\in\M).
\end{equation}
Then $\pi H$ is a smooth embedding whose image does not contain zero. There exists a smooth
uniformly elliptic operator
\[
 F(M)=\tfrac14\tr M+g(\pi M),\qquad
 F(0)=F(H(p)+Z)=0\quad(p\in\M,\ Z\in W),
\]
with $g$ constant outside a ball in $E$.
\end{proposition}

\begin{proof}
Adjoin a point $p_0$ with $H(p_0)=0$ and $d(p_0,p)=1+\operatorname{diam}\M$ for
$p\in\M$. By compactness and the second inequality in \eqref{eq:criterion}, the first
inequality still holds after decreasing $b$ if necessary. For $D=H(p)-H(q)$, adding the estimates
for $D$ and $-D$ in \eqref{eq:criterion} and
using \eqref{eq:support} gives $|\pi D|\geq b\,d(p,q)$. Thus $\pi H$ is injective, and taking
limits along curves shows that its differential
is also injective. Compactness gives the embedding.

We first extend the prescribed values to a Lipschitz function. On $K=\pi H(\M)\cup\{0\}$
set $g_0(\pi H(p))=-\tr H(p)/4$ and $g_0(0)=0$. If $L>b$ is a
Lipschitz constant for $H$ on the enlarged space, then
\[
 -\tfrac14\tr D\leq\LW(\pi D)-b\,d(p,q)
 \leq (1-b/L)\LW(\pi D).
\]
Thus $g_0(X)-g_0(Y)\leq\kappa\LW(X-Y)$ on $K$, with $\kappa=1-b/L<1$.
Fix $\kappa<\theta<1$. Following \cite[Lemma~5.1]{ChuJordan}, set
\[
 m(X)=\min_{Y\in K}\{g_0(Y)+\theta\LW(X-Y)\}.
\]
We have $m=g_0$ on $K$ and, by subadditivity,
\begin{equation}\label{eq:slope}
 m(X)-m(Y)\leq\theta\LW(X-Y)\qquad(X,Y\in E).
\end{equation}
Truncating $m$ from above at $1+\max_Kg_0$ preserves both properties and makes $m$ constant
outside a ball by \eqref{eq:support}.

Mollification preserves \eqref{eq:slope} but may change the values on $K$. To correct
them, we show that a standard mollification $m_\delta$ at scale $\delta$ satisfies
\begin{equation}\label{eq:tangent}
 \norm{m_\delta|_K-g_0}_{C^1(K)}\leq C\delta.
\end{equation}
The uniform estimate follows from Lipschitz continuity. Fix $X\in K$ and a differentiability
point $Y$ of $m$ with $|X-Y|\leq\delta$. For $\delta$ small the truncation is inactive. Any
minimizer $Z$ at $Y$ satisfies
\[
 \theta\LW(Y-Z)\leq g_0(X)-g_0(Z)+\theta\LW(Y-X)
 \leq\kappa\LW(Y-Z)+C\delta.
\]
Hence $|Z-X|\leq C\delta$. For any smooth curve $Z(t)$ in $K$ through $Z$,
\[
 m(Y+Z(t)-Z)-m(Y)\leq g_0(Z(t))-g_0(Z),
\]
with equality at $t=0$. Differentiating gives $Dm(Y)|_{T_ZK}=dg_0(Z)$. Since the tangent
projections vary smoothly and $Dm$ is bounded, for any unit $V\in T_XK$ we obtain
\[
 |Dm(Y)[V]-dg_0(X)[V]|\leq C\delta.
\]
Averaging this estimate, which holds for almost every $Y\in B_\delta(X)$, proves
\eqref{eq:tangent}.

Let $\Pi$ be the nearest point projection in a tubular neighborhood of $K$ and let $\chi$ be a
smooth cutoff supported there, equal to one near $K$. Set
\[
 g=m_\delta+\chi\big((g_0-m_\delta|_K)\circ\Pi\big).
\]
Then $g|_K=g_0$ and the correction has $C^1$ norm at most $C\delta$. Fix
$\theta<\theta'<1$. For $\delta$ small, \eqref{eq:slope} and \eqref{eq:support} give
\[
 Dg(X)[V]\leq\theta\LW(V)+C\delta|V|\leq\theta'\LW(V),\qquad X,V\in E.
\]
It follows that $DF(M)[D]\leq(1-\theta')\tr D/4+\theta'\LW(D)$. For $N\geq0$ we have
$\LW(-N)\leq0$ and $\LW(N)\leq\tr N$. Applying the bound for $DF$ to $\pm N$ and integrating
gives \eqref{eq:ellipticity} with $\lambda=(1-\theta')/4$ and $\Lambda=\lambda+\theta'$. The
prescribed values of $g$ yield the conclusion.
\end{proof}

\section{The homogeneous profile}\label{sec:base}

For $x\in\mathbb S^3$ write $[x]=\{x,-x\}\in\RP$ and set
\[
 d([x],[x'])=\min\{|x-x'|,|x+x'|\},\qquad H_a([x])=D^2u_a(x),
\]
where $u_0=r^2P/4$. Evenness makes $H_a$ well defined on $\RP$. Since $B(v)=0$ precisely when
the two complex components of $v$ are collinear over $\R$, we have
\[
 \cone\coloneqq\{B=0\}=\bigcup_{\psi\in\R}e^{i\psi}\R^2,\qquad
 \pos(M)\coloneqq\max_{v\in\cone,\ |v|=1}M[v,v].
\]
Testing with $A=v\otimes v$ gives $\mathcal L_{\R\Bcal}(M)\geq\pos(M)$.

\begin{proposition}\label[proposition]{prop:estimate}
There exist $a_0\in(0,1)$ and $c>0$ such that
\begin{equation}\label{eq:estimate}
 \pos(H_a(p)-H_a(q))\geq ca^{3/2}d(p,q)
 \qquad (0<a<a_0,\ p,q\in\RP).
\end{equation}
\end{proposition}

We begin with $a=0$. For which pairs of points does the difference of the Hessians
fail to take both signs on $\cone$? The zero set of $G$ on $\mathbb S^2$ consists of the four points
\[
 z=0,\qquad y_1=\pm1/\sqrt2,\qquad y_2=\pm1/\sqrt2.
\]
Each has a circle as its inverse image under the Hopf map, since
$\eta/\xi=(y_2+iz)/(1+y_1)$ when $\xi\ne0$. We call these circles and their projections
onto $\RP$ the \emph{exceptional circles}.

\subsection{Restriction of the Hessian to the cone}
Let $M_\psi$ denote the restriction of $M$ to $e^{i\psi}\R^2$ in the basis $e^{i\psi}(1,0),
e^{i\psi}(0,1)$. The average $\ov M=(M_\psi+M_{\psi+\pi/2})/2$ is independent of $\psi$. For
$M=D^2u$ we have
\begin{equation}\label{eq:traces}
 2\ov M_{11}=\Delta_\xi u,\qquad 2\ov M_{22}=\Delta_\eta u,
\end{equation}
where $\Delta_\xi$ and $\Delta_\eta$ act on the two real coordinate planes.

Write $h=(y_1,y_2)$, $J=\operatorname{diag}(1,-1)$, $P(h)=h^TJh$ and
\[
 b(h)=Jh+\tfrac12P(h)h.
\]
For $x=(\xi,\eta)\in\mathbb S^3$ and $M=D^2u_0(x)$, we claim that
\begin{equation}\label{eq:split}
 M_\psi=-P I+\begin{pmatrix} b_1&b_2\\b_2&-b_1\end{pmatrix}
             +\Rea(e^{2i\psi}S(x)),
\end{equation}
where, for $c=(-\eta,\xi)^T$,
\begin{equation}\label{eq:rank}
 S(x)=\gamma(x)cc^T,\qquad |\gamma|^2=G,\qquad
 S(e^{i\theta}x)=e^{-2i\theta}S(x).
\end{equation}

Indeed, write $Y_j=x^*A_jx$, with $A_1=J$ and
$A_2=\left(\begin{smallmatrix}0&1\\1&0\end{smallmatrix}\right)$. As $x^T(A_j-y_jI)\ov x=0$, we
can write $(A_j-y_jI)\ov x=\alpha_j c$. Taking norms and using $(A_1\pm A_2)^2=2I$ gives
\[
 |\alpha_j|^2=1-y_j^2,\qquad
 |\alpha_1\pm\alpha_2|^2=2-(y_1\pm y_2)^2.
\]
For $v=e^{i\psi}q$, $q=(s,t)\in\R^2$, differentiation gives
\[
 D^2\left(\frac{Y_j^2}{4r^2}\right)[v,v]
 =y_jY_j(q)-\tfrac12 y_j^2|q|^2+2\big(\Rea(e^{i\psi}\alpha_j c^Tq)\big)^2.
\]
Subtracting the two identities, using $2(\Rea w)^2=|w|^2+\Rea(w^2)$ and
$2|c^Tq|^2=|q|^2-h\cdot(s^2-t^2,2st)$, yields \eqref{eq:split} with $\gamma=\alpha_1^2-\alpha_2^2$. Thus
\[
 |\gamma|^2=\big(2-(y_1+y_2)^2\big)\big(2-(y_1-y_2)^2\big)=P^2+4z^2.
\]
Under $x\mapsto e^{i\theta}x$, $c$ is multiplied by $e^{i\theta}$ and each $\alpha_j$ by
$e^{-2i\theta}$, proving \eqref{eq:rank}.

\subsection{An inequality on the disk}
The eigenvalues of the difference of two averages in \eqref{eq:split} are $-\delta P\pm|\delta
b|$, where $\delta$ denotes the difference. The following lemma shows that they have opposite
signs whenever the two values of $h$ are distinct.

\begin{lemma}\label[lemma]{lem:disk}
For distinct $h,h'$ in the closed unit disk,
\[
 |P(h)-P(h')|<|b(h)-b(h')|.
\]
Moreover, $|DP(h)[d]|<|Db(h)[d]|$ for every $d\ne0$ if $|h|<1$ or $P(h)\ne0$.
\end{lemma}

\begin{proof}
In an orthonormal basis in which $J(u,v)=(v,u)$ we have
\[
 P=2uv,\qquad f\coloneqq Jb=\big(u(1+v^2),v(1+u^2)\big).
\]
Write $h=(u,v)+d$ and $h'=(u,v)-d$, with $d=(s,t)$. Let $\delta$ denote half the difference.
Setting $w=(v,u)$, we obtain
\[
 \delta P=2w\cdot d,\qquad \delta f=Qd+w\,\delta P,\qquad
 Q=\operatorname{diag}(1-v^2+t^2,1-u^2+s^2).
\]
For a directional derivative at $(u,v)$, the same formulas hold with
$Q=\operatorname{diag}(1-v^2,1-u^2)$. In the first case the midpoint lies in the open disk. In
the second, the hypotheses exclude $(\pm1,0)$ and $(0,\pm1)$. Thus $|u|,|v|<1$ in both cases.

In particular, $Q>0$ and $\delta f=(Q+2w\otimes w)d\ne0$. Put $z_0=Q^{-1}w$ and $S=w\cdot z_0$. Then
\[
 z_0\cdot\delta f=(\tfrac12+S)\delta P.
\]
Since $Q_{ii}+w_i^2\geq1$ and $w_i(z_0)_i\geq0$,
\[
 |z_0|^2\leq z_0\cdot Qz_0+\sum_iw_i^2(z_0)_i^2
 \leq S+S^2<(\tfrac12+S)^2.
\]
Cauchy's inequality now gives $|\delta P|<|\delta f|=|\delta b|$.
\end{proof}

\begin{proposition}\label[proposition]{prop:base}
For distinct $p,q\in\RP$, the difference $H_0(p)-H_0(q)$ takes both signs on $\cone$ unless
$p,q$ belong to the same exceptional circle. Away from the four circles, $dH_0(p)[X]$ takes both
signs on $\cone$ for every $X\ne0$.
\end{proposition}

\begin{proof}
Let $M=H_0([x])$ and let $\delta$ denote a difference or a derivative as in the statement.
Reversing the order or the direction if necessary, suppose $\delta M_\psi\geq0$ for every
$\psi$. Averaging gives $-\delta P\geq|\delta b|$. By \Cref{lem:disk}, $\delta h=0$, since $G>0$
implies $|h|<1$ or $P\ne0$ in the differential case. Thus $\delta M_\psi$ and $\delta
M_{\psi+\pi/2}$ are positive semidefinite with zero sum. By \eqref{eq:split}, $\delta S=0$.

When $S(x)\ne0$, its complex kernel is $\C x$. Hence $S(x)=S(x')$ implies $x'=e^{i\theta}x$ and,
by \eqref{eq:rank}, $e^{-2i\theta}=1$. When both matrices vanish, equality of $h$ places the
points on the same exceptional circle. Conversely, \eqref{eq:split} is constant along each such
circle for fixed $\psi$.

For a derivative off the circles, differentiating $S(x)x=0$ gives $S(x)\delta x=0$. Since
$\delta x$ is tangent to $\mathbb S^3$, we have $\delta x=itx$ for some $t\in\R$. Now $\delta
S=-2itS(x)=0$ implies $t=0$, a contradiction.
\end{proof}

\section{The estimate for differences of Hessians}\label{sec:estimate}

\subsection{Rescaling near the exceptional circles}
A real rotation of $(\xi,\eta)$ through an angle $\theta$ rotates $(Y_1,Y_2)$ through $2\theta$
and preserves $B$. Choosing $2\theta$ to be an odd multiple of $\pi/4$, we may assume that the
circle under consideration is $\{\eta=0\}$ and that $P=\pm2y_1y_2$ in the new coordinates. The
change $(\xi,\eta)\mapsto(\ov\xi,-\ov\eta)$ preserves $B$ and reverses $y_2$, so we may take the
plus sign. All these changes preserve $\cone$.

For $\xi\ne0$, write $w=\eta/\xi=p+iq$. In these coordinates,
\begin{equation}\label{eq:chart}
 P=\frac{4p(1-|w|^2)}{(1+|w|^2)^2},\qquad
 z=\frac{2q}{1+|w|^2},\qquad
 u_0(x)-\Rea(\ov\xi\eta)=-\frac{2p|\eta|^2}{1+|w|^2}.
\end{equation}
Let $T_\rho(\xi,\eta)=(\xi,\rho\eta)$ and set
\begin{equation}\label{eq:rescaling}
 V_{a,\rho}(x)=\frac{u_a(T_\rho x)-\rho\Rea(\ov\xi\eta)}{\rho^3},
 \qquad \sqrt a\leq\rho\leq1.
\end{equation}

\begin{lemma}\label[lemma]{lem:limits}
As $a\downarrow0$, $u_a\to u_0$ in $C^2_{\loc}(\R^4\setminus\{0\})$ and in
$C^3_{\loc}(\{G>0\})$. If, in addition, $\rho\to0$ and
\[
 a/\rho^2\to A,\qquad \log\rho^2/\log a\to\ell,
\]
then $V_{a,\rho}$ converges in $C^2_{\loc}(\{\xi\ne0\})$ to
\begin{equation}\label{eq:model}
 W(\xi,\eta)=|\eta|^2\Rea(\beta w)+AB(\xi,\eta)\log|\xi|,
 \qquad \beta=-2(1-\ell)+2i\ell.
\end{equation}
The convergence is locally in $C^3$ wherever $\xi\ne0$ and $A+|w|^2>0$.
\end{lemma}

\begin{proof}
For $y=(s,t)\in\R^2$ write $\Ccal(y)=(s-t)|y|^2$ and $L_a(y)=\Ccal(y)\log(a+|y|^2)/\log a$. The
correction to $u_0$ in \eqref{eq:profile} is $r^2L_a(P,2z)/32$. By homogeneity,
\begin{equation}\label{eq:cubic}
 \frac{L_a(\rho y)}{\rho^3}
 =\frac{\log\rho^2}{\log a}\Ccal(y)+
   \frac{\Ccal(y)\log(a/\rho^2+|y|^2)}{\log a}.
\end{equation}
For $0<b\leq1$, $0<|y|\leq1$ and $j=0,1,2$, direct differentiation gives
\[
 \abs{D^j\big(\Ccal(y)\log(b+|y|^2)\big)}
 \leq C|y|^{3-j}(1+|\log|y||).
\]
Thus the last term in \eqref{eq:cubic} tends to zero in $C^2_{\loc}$ and in $C^3$ on compact
subsets of $\{A+|y|^2>0\}$ when $a/\rho^2\to A$. Taking $\rho=1$ proves the first assertion.

For $\rho\to0$, \eqref{eq:chart} gives $(P,2z)(T_\rho x)/\rho\to4(p,q)$ smoothly on compact
subsets of $\{\xi\ne0\}$. The contribution of the correction to \eqref{eq:rescaling} therefore
converges to
\[
 \frac{|\xi|^2}{32}\ell\Ccal(4p,4q)=2\ell(p-q)|\eta|^2.
\]
By \eqref{eq:chart} and $B(T_\rho x)=\rho B(x)$, the remaining terms are
\[
 -\frac{2p|\eta|^2}{1+\rho^2|w|^2}
 +\frac{a}{\rho^2}B(x)\log|T_\rho x|.
\]
Passing to the limit gives \eqref{eq:model}.
\end{proof}

\subsection{The linear equation for the limiting profiles}
We have $A,\ell\in[0,1]$ and $\beta\ne0$. If $A>0$, then $\log\rho^2=\log a+O(1)$, so $\ell=1$
and $\beta=2i$. Since $\Rea(\beta\eta/\xi)$ and $\log|\xi|$ are harmonic in $\xi$ away from
zero, we obtain
\[
 \Delta_\xi W=2A\,\frac{B}{|\xi|^2}=4Aq,\qquad
 \Delta_\eta W=8\Rea(\beta w).
\]
Consequently, every limiting profile satisfies
\begin{equation}\label{eq:linear}
 4\Delta_\xi W+A\Delta_\eta W=0\qquad\text{in }\{\xi\ne0\}.
\end{equation}
For $A=0$, this only gives harmonicity in $\xi$. The following argument covers both cases.

\begin{proposition}\label[proposition]{prop:model}
Let $M(\theta,w)=D^2W(e^{i\theta}(1,w))$, with $(\theta,w)\in(\R/\pi\mathbb Z)\times\C$. The
difference of $M$ at distinct parameters takes both signs on $\cone$ unless $A=0$ and $w=w'=0$.
The same holds for every nonzero parameter derivative unless $A=0$ and $w=0$.
\end{proposition}

\begin{proof}
As in \Cref{prop:base}, assume $\delta M_\psi\geq0$ for every $\psi$, where $\delta$ denotes a
difference or a derivative in the parameters. By \eqref{eq:traces} and \eqref{eq:linear},
\[
 4(\delta\ov M)_{11}+A(\delta\ov M)_{22}=0.
\]
In particular, $(\delta\ov M)_{11}=0$, even when $A=0$. The $(1,1)$ entries of $\delta M_\psi$ and
$\delta M_{\psi+\pi/2}$ are nonnegative and add up to zero. Hence both vanish. Since
$|(\delta M_\psi)_{12}|^2\leq(\delta M_\psi)_{11}(\delta M_\psi)_{22}$, the mixed entry
also vanishes.

We now recover the parameters from the first row of $M_\psi$ as $\psi$ varies. Write
$\partial_\xi=(\partial_{x_1}-i\partial_{x_2})/2$
and similarly for $\eta$. By the chain rule, for $(z_1,z_2)=(\xi,\eta)$,
\[
 (M_\psi)_{1j}=2\Rea\big(W_{\xi\bar z_j}+e^{2i\psi}W_{\xi z_j}\big),\qquad j=1,2.
\]
Since $B=i(\xi\ov\eta-\ov\xi\eta)$,
\[
 W_\xi=-\frac{\beta\eta^2\ov\eta}{2\xi^2}
        +A\left(i\ov\eta\log|\xi|+\frac{B}{2\xi}\right).
\]
At $e^{i\theta}(1,w)$ it follows that $W_{\xi\ov\xi}=Aq$ and
\[
 K_0\coloneqq W_{\xi\xi}=e^{-2i\theta}(\beta|w|^2w+iAp),\qquad
 K_1\coloneqq 2W_{\xi\eta}=-e^{-2i\theta}(2\beta|w|^2+iA).
\]
Comparing the constant and oscillatory parts gives $\delta(Aq)=\delta K_0=\delta K_1=0$. As
$A=0$ or $\beta=2i$, we have $|K_1|=2|\beta||w|^2+A$. If $K_1=0$, we are in the exceptional case.
Otherwise $|w|^2$ is determined by $|K_1|$ and
\[
 e^{-2i\theta}=-\frac{K_1}{2\beta|w|^2+iA},\qquad
 w=\frac{e^{2i\theta}K_0-Aq}{\beta|w|^2+iA}.
\]
These formulas give a smooth inverse, so the parameters coincide, or the tangent vector is zero.
Both alternatives are impossible.
\end{proof}

\subsection{Compactness at the two scales}
We use the following observation twice. Suppose $H_k\to H$ locally uniformly, $p_k\ne q_k$,
$p_k\to p$, $q_k\to q$ and
\begin{equation}\label{eq:compactness}
 \pos(H_k(p_k)-H_k(q_k))\leq o(1)d(p_k,q_k).
\end{equation}
If $p\ne q$, then $\pos(H(p)-H(q))\leq0$. If $p=q$ and the convergence is locally in $C^1$ near
$p$, then $\pos(dH(p)[X])\leq0$ for some $X\ne0$. Indeed, in local coordinates we may assume
$(p_k-q_k)/d(p_k,q_k)\to X\ne0$ along a subsequence. Integrating the differential along the
segment gives convergence of the corresponding difference quotients to $dH(p)[X]$.

\begin{proof}[Proof of \Cref{prop:estimate}]
If \eqref{eq:estimate} fails, there are $a_k\downarrow0$ and distinct points $p_k,q_k\in\RP$ such that
\[
 \pos(H_{a_k}(p_k)-H_{a_k}(q_k))\leq k^{-1}a_k^{3/2}d(p_k,q_k).
\]
Pass to a subsequence along which both points converge. By \Cref{lem:limits}, the Hessians
converge uniformly, and locally in $C^1$ off the circles. By the preceding observation and
\Cref{prop:base},
both limits lie on the same exceptional circle.

We drop the index $k$ and write the two points in the coordinates of \eqref{eq:chart} as
\[
 p_j=\left[\frac{e^{i\theta_j}(1,w_j)}{\sqrt{1+|w_j|^2}}\right],\qquad
 \rho=\max\{\sqrt a,|w_1|,|w_2|\},\qquad
 \widetilde p_j=(\theta_j,w_j/\rho),\quad j=1,2.
\]
Then $\rho\to0$ and $d(p_1,p_2)\leq C d(\widetilde p_1,\widetilde p_2)$, using the product
distance on the cylinder. This follows from the uniform Lipschitz bound for the parametrization
with $w$ replaced by $\rho w$ on $|w|\leq1$.

Let $H_{a,\rho}(\theta,w)=D^2V_{a,\rho}(e^{i\theta}(1,w))$. For any unit $v\in\cone$ we have
$T_\rho v\in\cone$ and $|T_\rho v|\leq1$. Differentiating \eqref{eq:rescaling} twice, the
subtracted quadratic cancels in the difference and the radial terms in \eqref{eq:radial} vanish
on $\cone$. Hence
\begin{align*}
 &\big(H_{a,\rho}(\widetilde p_1)-H_{a,\rho}(\widetilde p_2)\big)[v,v]\\
 &\qquad=\rho^{-3}\big(H_a(p_1)-H_a(p_2)\big)[T_\rho v,T_\rho v]\\
 &\qquad\leq\frac{a^{3/2}}{k\rho^3}d(p_1,p_2)
 \leq\frac Ck d(\widetilde p_1,\widetilde p_2).
\end{align*}
Thus \eqref{eq:compactness} holds for the rescaled Hessians. Pass to a further subsequence along
which the limits in \Cref{lem:limits} exist and the rescaled points converge to $(\theta,w)$ and
$(\theta',w')$. By construction,
\[
 \max\{\sqrt A,|w|,|w'|\}=1.
\]
If the limits are distinct, uniform convergence of the Hessians contradicts
\Cref{prop:model}. If they coincide, then $A=1$ or $|w|=1$. In either case
\Cref{lem:limits} gives local $C^1$ convergence of the Hessians, and we reach a
contradiction by applying \Cref{prop:model} to the limiting derivative.
\end{proof}

\begin{proof}[Proof of \Cref{thm:log}]
Take $W=\R\Bcal$. By \Cref{prop:estimate}, it remains to compare $H_a$ with zero in
\eqref{eq:criterion}. The orthogonal map
\[
 T(\xi,\eta)=\tfrac{i}{\sqrt2}(\xi+\eta,\xi-\eta)
\]
interchanges $Y_1$ and $Y_2$ and reverses $B$. Thus $T\cone=\cone$, $u_a(Tx)=-u_a(x)$ and
$H_a([Tx])=-T H_a([x])T^T$. Since $T^2=-I$, we have $x\perp Tx$. By \eqref{eq:estimate} and
subadditivity,
\[
 \sqrt2\,ca^{3/2}\leq\pos\big(\pm(H_a([x])-H_a([Tx]))\big)
 \leq2\pos(\pm H_a([x])).
\]
Since $\tr\Bcal=0$, \Cref{prop:operator} and \eqref{eq:radial} give $F(D^2u_a)=0$ away from zero.

Since $u_a(x)=O_a(r^2(1+|\log r|))$, we have $Du_a(0)=0$. Away from zero,
\[
 Du_a(x)=D\Phi_a(x)+a\frac{B(x)}{|x|^2}x+a\Bcal x\log|x|.
\]
The first two terms are smooth and one-homogeneous, hence Lipschitz after extension by zero. For
$0<|y|\leq|x|\leq1$ and $d=|x-y|>0$,
\[
 \abs{x\log|x|-y\log|y|}
 \leq d\,\abs{\log|x|}+|y|\log\frac{|x|}{|y|}
 \leq d(1+\log(2/d)).
\]
By continuity, the estimate extends to $y=0$, proving the asserted H\"older regularity. Finally,
for $\omega_\pm=(1,\pm i)/\sqrt2$,
\begin{equation}\label{eq:rays}
 \frac{u_a(r\omega_\pm)}{r^2}=\Phi_a(\omega_\pm)\pm a\log r\longrightarrow\mp\infty
 \qquad\text{as }r\downarrow0.
\end{equation}
This excludes a Lipschitz gradient and any $C^2$ test function touching at zero from either
side. The viscosity inequalities at zero follow.
\end{proof}

\begin{remark}\label[remark]{rem:power}
In $B_1$ we can also pass from the logarithm to a power. Fix $a$ as in \Cref{thm:log}.
For $0<\delta<\delta_0(a)<1$, the function
\[
 w_\delta(x)=|x|^{-\delta}\left(\Phi_a(x)-\frac a\delta B(x)\right),\qquad
 x\ne0,\qquad w_\delta(0)=0,
\]
solves $F_\delta(D^2w_\delta)=0$ in $B_1$ in the viscosity sense, for some smooth
uniformly elliptic $F_\delta$ with $F_\delta(0)=0$. The ellipticity constants can be
chosen independently of $\delta$. By homogeneity, $w_\delta\in C^{1,1-\delta}(B_1)$
and no larger H\"older exponent for the gradient is possible at zero.

Let us outline the proof. Away from zero, $w_\delta+(a/\delta)B$ extends smoothly
to $\delta=0$, with value $u_a$. Thus
\[
 J_\delta([\omega])\coloneqq D^2w_\delta(\omega)
 =-\frac a\delta\Bcal+H_a([\omega])+O_a(\delta).
\]
To account for the factor $r^{-\delta}$ in $D^2w_\delta(r\omega)$, set
\[
 L_\delta(M)=-\frac{\delta}{a}\frac{\Bcal:M}{|\Bcal|^2},\quad
 s_\delta=L_\delta(J_\delta),\quad
 X_\delta=\frac{\pi J_\delta}{s_\delta},\quad
 b_\delta=-\frac{\tr J_\delta}{4s_\delta}.
\]
Since $\pi\Bcal=0$ and $\tr\Bcal=0$, the last three quantities extend smoothly to
$\delta=0$, with $s_0=1$, $X_0=\pi H_a$ and $b_0=g\circ X_0$.

By \Cref{prop:operator}, $X_0$ embeds $\RP$ into $E\setminus\{0\}$, and so does
$X_\delta$ for small $\delta$. We can therefore find a smooth $g_\delta$ such that
\[
 g_\delta\circ X_\delta=b_\delta,\qquad
 \norm{g_\delta-g}_{C^1(E)}\leq C_a\delta.
\]
Indeed, the quotient $(b_\delta-g\circ X_\delta)/\delta$ extends smoothly to
$\delta=0$. Using a tubular neighborhood of the image of
$(\delta,p)\mapsto(\delta,X_\delta(p))$ and a cutoff, extend this quotient to a
smooth function $e(\delta,Y)$. After reducing $\delta_0$, we may take $e$ compactly
supported away from $Y=0$. Set $g_\delta=g+\delta e(\delta,\cdot)$.

Choose a smooth positive function $\chi$ equal to the identity on $[1/2,\infty)$
and constant on $(-\infty,1/4]$. Put
\[
 t=\chi(L_\delta(M)),\qquad Y=\pi M/t,\qquad
 F_\delta(M)=\tfrac14\tr M+t\,g_\delta(Y).
\]
For $M=D^2w_\delta(r\omega)=r^{-\delta}J_\delta([\omega])$ and $0<r\leq1$, we have
$t=r^{-\delta}s_\delta$ since $s_\delta\geq1/2$. Thus $Y=X_\delta$ and $F_\delta(M)=0$.
Moreover,
\[
 DF_\delta(M)[N]=\tfrac14\tr N+Dg_\delta(Y)[\pi N]
 +\big(g_\delta(Y)-Dg_\delta(Y)[Y]\big)Dt(M)[N].
\]
Since $|Dt|\leq C_a\delta$ and the $g_\delta$ are constant outside a fixed ball,
$DF_\delta(M)=DF(Y)+O_a(\delta)$ uniformly in $M$. This gives uniform ellipticity.
Finally, $B(\omega_\pm)=\pm1$ on the two rays in \eqref{eq:rays}. Thus
$w_\delta(r\omega_\pm)/r^2\to\mp\infty$ as $r\downarrow0$, excluding $C^2$ tests at zero.
\end{remark}

\section{A solution with Lipschitz gradient}\label{sec:periodic}

Fix $0<a<a_0$. To replace the logarithmic term by a rotation, consider the orthogonal maps
\[
 O_\tau(\xi,\eta)=\left(\xi\cos\tfrac\tau2-i\eta\sin\tfrac\tau2,\,
                         \eta\cos\tfrac\tau2-i\xi\sin\tfrac\tau2\right).
\]
They form a one-parameter group, with $O_{\tau+2\pi}=-O_\tau$ and
\[
 Y_1\circ O_\tau=Y_1\cos\tau+B\sin\tau,\qquad
 \partial_\tau(Y_1\circ O_\tau)=B\circ O_\tau.
\]
To recover the coefficient $a$ when $\tau=\epsilon\log|x|$, we multiply the first
quadratic form by $a/\epsilon$. More precisely, for $\epsilon>0$ and $x\ne0$, set
\begin{equation}\label{eq:periodic}
 v_\epsilon(x)=\frac a\epsilon Y_1(O_\tau x)+\Phi_a(O_\tau x),
 \qquad \tau=\epsilon\log|x|,\qquad v_\epsilon(0)=0.
\end{equation}
Since $r^{-2}v_\epsilon(ry)=v_\epsilon(O_{\epsilon\log r}y)$, the Hessian
$\widetilde H_\epsilon(\epsilon\log r,[\omega])=D^2v_\epsilon(r\omega)$ is well defined on
$(\R/2\pi\mathbb Z)\times\RP$.

\begin{lemma}\label[lemma]{lem:periodic}
For $\epsilon>0$ sufficiently small and $s=\dist_{\R/2\pi\mathbb Z}(\tau,\sigma)$,
\[
 \lambda_{\max}\big(\widetilde H_\epsilon(\tau,p)-\widetilde H_\epsilon(\sigma,q)\big)
 \geq c_a\big(s/\epsilon+d(p,q)\big).
\]
\end{lemma}

\begin{proof}
Taylor's formula on $1/2<|y|<2$ gives
\[
 v_\epsilon(y)=\frac a\epsilon Y_1(y)+aB(y)\log|y|+\Phi_a(y)+O_{C^3}(\epsilon)
 =\frac a\epsilon Y_1(y)+u_a(y)+O_{C^3}(\epsilon).
\]
Differentiating twice and using the scaling above, we obtain, with $A_\tau=D^2(Y_1\circ O_\tau)$,
\begin{equation}\label{eq:expansion}
 \widetilde H_\epsilon(\tau,p)=\frac a\epsilon A_\tau+
 O_\tau^T H_a(O_\tau p)O_\tau+R_\epsilon(\tau,p),\qquad
 \norm{R_\epsilon}_{C^1}\leq C_a\epsilon.
\end{equation}
Here $O_\tau[\omega]=[O_\tau\omega]$ and the $C^1$ bound follows by composition with the smooth
family of rotations.

Choose lifts with $|\tau-\sigma|=s$ and put $m=(\tau+\sigma)/2$. Then
\[
 A_\tau-A_\sigma=2\sin\frac{\tau-\sigma}{2}\,O_m^T\Bcal O_m.
\]
Replacing the rotations in the second term of \eqref{eq:expansion} by $O_m$ costs at most
$C_as$. Thus, after conjugation by $O_m$, the difference in the statement equals
\[
 H_a(O_mp)-H_a(O_mq)+t\Bcal+E,\quad
 t=\frac{2a}{\epsilon}\sin\frac{\tau-\sigma}{2},\quad
 |E|\leq C_a(s+\epsilon d(p,q)).
\]
Write $d=d(p,q)$. Testing on $\cone$ and using \eqref{eq:estimate} gives a lower bound
$ca^{3/2}d$ for the largest eigenvalue before adding $E$. Since $\Bcal$ has eigenvalues $\pm2$
and $H_a$ is Lipschitz, a second lower bound is $2|t|-C_ad$. Hence
\[
 \max\{ca^{3/2}d,2|t|-C_ad\}\geq c_a(d+|t|).
\]
As $|t|\geq 2as/(\pi\epsilon)$, the error is absorbed for $\epsilon$ sufficiently small.
\end{proof}

\begin{proof}[Proof of \Cref{thm:periodic}]
For $W=\{0\}$, $\LW=\lambda_{\max}$. Since $A_\tau$ has eigenvalues $\pm2$, \eqref{eq:expansion}
gives $\lambda_{\max}(\pm\widetilde H_\epsilon)\geq2a/\epsilon-C_a>0$ for small $\epsilon$. In
view of \Cref{lem:periodic}, we may apply \Cref{prop:operator} to obtain the equation away from
zero. For fixed $\epsilon$ we have $|v_\epsilon(x)|\leq C|x|^2$, $|Dv_\epsilon(x)|\leq C|x|$ and
$|D^2v_\epsilon(x)|\leq C$ for $x\ne0$. Integrating along line segments, splitting at zero if
necessary, gives a globally Lipschitz gradient.

To check the equation at zero, we use the argument in \cite{ChuMatrices, ChuJordan}, valid for
any $C^1$ function $v$ solving the equation classically away from zero. Let $\varphi$ touch $v$
from above at zero and maximize
\[
 v(x)-\varphi(x)-|x|^4-\delta x_1
\]
in a small closed ball centered at zero. As $\delta\downarrow0$, the maximizers converge to zero
and are nonzero since the gradient at zero is $-\delta e_1$. Applying the equation at these
points and passing to the limit gives $F(D^2\varphi(0))\geq0$. The argument from below is
analogous.

Finally, for $\omega=(1,0)$ and $r_k=e^{-k\pi/\epsilon}$, $O_{-k\pi}\omega$ is, up to sign,
$(1,0)$ for even $k$ and $(0,-i)$ for odd $k$. At both points $P=G=1$ and $z=0$. Therefore
\begin{equation}\label{eq:two-limits}
 \frac{v_\epsilon(r_k\omega)}{r_k^2}=(-1)^k\frac a\epsilon+\Phi_a(\omega),
\end{equation}
which rules out twice differentiability at zero.
\end{proof}

\section{Real analytic operators}\label{sec:analytic}

We now explain the need to perturb the operator and the solution simultaneously. For the operator in
the proof of \Cref{thm:log}, adding any multiple of $B$ to the solution leaves the
equation unchanged. The linearization in the angular profile therefore has a nontrivial
kernel. We use the freedom to vary the operator to add a negative zeroth-order term to
the linearization, up to an arbitrarily small error.

\subsection{Perturbation of the equation}
Let $h\mapsto H_h$ be an affine differential operator of order two with smooth coefficients,
taking scalar functions on $\M$ to $\Sym$-valued functions. Suppose that $H_{h_0}$ satisfies the
assumptions of \Cref{prop:operator} for some $h_0\in C^\infty(\M)$, and let $F$ be the operator
given there.

\begin{proposition}\label[proposition]{prop:analytic}
Suppose the linearization of $h\mapsto F(H_h)$ at $h_0$ is uniformly elliptic on $\M$. For each
$\alpha\in(0,1)$ there exist $h_*\in C^\infty(\M)$ arbitrarily close to $h_0$ in $C^{2,\alpha}$
and a uniformly elliptic rational operator $F_*$ without real poles such that
\[
 F_*(0)=F_*(H_{h_*}(p)+Z)=0\qquad(p\in\M,\ Z\in W).
\]
\end{proposition}

\begin{proof}
Identify $E$ isometrically with $\R^m$ and consider the inverse stereographic projection
\[
 \sigma(Y)=\frac{(2Y,|Y|^2-1)}{1+|Y|^2},\qquad o=\sigma(0),\qquad
 \iota=\sigma\circ\pi H_{h_0}.
\]
Then $\iota$ embeds $\M$ into $\mathbb S^m\setminus\{o\}$. Since $g$ is constant outside a ball,
$q_0=g\circ\sigma^{-1}$ extends smoothly to $\mathbb S^m$, with $q_0(o)=0$. In particular,
\[
 F(M)=\tfrac14\tr M+q_0(\sigma(\pi M)).
\]

We will approximate $q_0$ by polynomials on the sphere. To this end, set
\[
 P_N f(X)=c_N\int_{\mathbb S^m}\left(\frac{1+X\cdot Y}{2}\right)^N f(Y)\,dS(Y),
 \qquad P_N1=1,\qquad P_N^0f=P_Nf-P_Nf(o).
\]
For $j=1,3$ and $f\in C^{j+1}(\mathbb S^m)$ with $f(o)=0$,
\begin{equation}\label{eq:polynomials}
 \norm{P_N^0f-f}_{C^j}\leq C\delta_N\norm{f}_{C^{j+1}},\qquad \delta_N\to0.
\end{equation}
Indeed, let $\delta_N$ be the mean of $|X-Y|$ under the normalized kernel. It is independent of
$X$ and tends to zero, as follows by comparing the mass outside $B_r(X)$ with that in
$B_{r/2}(X)$ for any fixed $0<r<1$. Thus $\norm{P_Nf-f}_\infty\leq C\delta_N\norm f_{C^1}$.
Since $P_N$ commutes with rotations, it commutes with the vector fields
$X_i\partial_j-X_j\partial_i$, which span each tangent space. Applying the estimate to
successive derivatives of $f$ along these fields and subtracting the value at $o$ proves
\eqref{eq:polynomials}.

Set $\mathcal X=C^{2,\alpha}(\M)$, $\mathcal Y=C^{0,\alpha}(\M)$ and define
\[
 \mathcal P(q,h)=\tfrac14\tr H_h+q(\sigma(\pi H_h)).
\]
By the chain rule and the H\"older product estimate, $\mathcal P:C^3(\mathbb S^m)\times\mathcal
X\to\mathcal Y$ is continuously differentiable. We have $\mathcal P(q_0,h_0)=0$ and $D_q\mathcal
P(q_0,h_0)[p]=p\circ\iota$. Write $L=D_h\mathcal P(q_0,h_0)$. Choosing
$\mu>\max\{0,\sup_{\M}L(1)\}$, we have
\[
 L-\mu I:\mathcal X\longrightarrow\mathcal Y
 \quad\text{is an isomorphism}.
\]
Indeed, take $\Delta_{\M}=\diver\nabla$ for any smooth metric on $\M$. The zeroth-order
coefficient stays strictly negative along the interpolation from $\Delta_{\M}-\mu I$ to $L-\mu
I$. The assertion follows from the maximum principle, the Schauder estimates and the method of
continuity.

Using the nearest point projection onto $\iota(\M)$ and a cutoff supported away from $o$, extend
$k\in\mathcal X$ linearly to $\mathcal E k$ on $\mathbb S^m$ with
\[
 (\mathcal E k)\circ\iota=k,\qquad (\mathcal E k)(o)=0,\qquad
 \norm{\mathcal E k}_{C^2}\leq C\norm{k}_{\mathcal X}.
\]
For $T_Nk=\mu P_N^0(\mathcal E k)$, \eqref{eq:polynomials} gives
\[
 \norm{(T_Nk)\circ\iota-\mu k}_{\mathcal Y}
 \leq C\mu\norm{P_N^0(\mathcal E k)-\mathcal E k}_{C^1}
 \leq C\mu\delta_N\norm{k}_{\mathcal X}.
\]
For $N$ large, the Neumann series therefore gives an isomorphism
$k\mapsto Lk-(T_Nk)\circ\iota$ from $\mathcal X$ onto $\mathcal Y$. For this fixed $N$, $T_N$ is
bounded from $\mathcal X$
to $C^3(\mathbb S^m)$ and takes values in the polynomials vanishing at $o$.

Consider $\mathcal P(q-T_Nk,h_0+k)$ at $(q_0,0)$. Its derivative in $k$ is precisely the above
isomorphism. Since $q_j=P_j^0q_0\to q_0$ in $C^3$, the implicit function theorem gives $k_j\to0$
in $\mathcal X$ with
\[
 \mathcal P(q_j-T_Nk_j,h_0+k_j)=0.
\]
For $j$ sufficiently large, set $q_*=q_j-T_Nk_j$, $h_*=h_0+k_j$ and
\[
 F_*(M)=\tfrac14\tr M+q_*(\sigma(\pi M)).
\]
This operator has the prescribed zeros since $q_*(o)=0$, $\tr Z=0$ and $\pi Z=0$ for $Z\in W$.
Its denominator is a power of $1+|\pi M|^2$. Moreover,
\[
 \sup_{M\in\Sym}|DF_*(M)-DF(M)|
 \leq 2\norm{q_*-q_0}_{C^1(\mathbb S^m)}<\lambda/2,
\]
since $\norm{D\sigma(Y)}=2/(1+|Y|^2)$ and $N$ is fixed. This proves uniform ellipticity.

By continuity, the linearization at $(q_*,h_*)$ is uniformly elliptic. In local coordinates,
taking difference quotients gives linear uniformly elliptic equations with locally uniform
$C^{0,\alpha}$ bounds on the coefficients and right-hand sides, since $h_*\in C^{2,\alpha}$ and
the equation is smooth. Interior Schauder estimates give $h_*\in C^{3,\alpha}$. Differentiating
and iterating proves smoothness.
\end{proof}

\subsection{Application to the two profiles}
\begin{proof}[Proof of \Cref{thm:analytic}]
For the logarithmic solution take $\M=\RP$, $W=\R\Bcal$ and $h_0=\Phi_a|_{\mathbb S^3}$.
Identifying functions on $\RP$ with their even lifts, let
\[
 U_h(x)=|x|^2h(x/|x|)+aB(x)\log|x|,\qquad H_h([\omega])=D^2U_h(\omega).
\]
Then $H_{h_0}=H_a$. Since $D(x/|x|)|_{x=\omega}=I-\omega\otimes\omega$, the principal quadratic
form of the linearization on a tangent covector $\zeta\perp\omega$ is
\[
 DF(H_a([\omega])):(\zeta\otimes\zeta)\geq\lambda|\zeta|^2.
\]
By \Cref{prop:analytic} and \eqref{eq:radial}, $F_*(D^2U_{h_*})=0$ away from zero.
The H\"older estimates in the proof of \Cref{thm:log} apply with $\Phi_a$ replaced by
$|x|^2h_*(x/|x|)$.
The two limits in \eqref{eq:rays} persist, excluding $C^{1,1}$ regularity in any
neighborhood of the origin and giving the viscosity inequalities at zero.

For the periodic solution fix $\epsilon$ as in the proof of \Cref{thm:periodic}, take
$\M=(\R/2\pi\mathbb Z)\times\RP$, $W=\{0\}$ and set
\begin{align*}
 h_0(\tau,[\omega])&=\frac a\epsilon Y_1(O_\tau\omega)+\Phi_a(O_\tau\omega),\\
 V_h(r\omega)&=r^2h(\epsilon\log r,[\omega]),\\
 H_h(\tau,[\omega])&=D_y^2\left(|y|^2h\left(\tau+\epsilon\log|y|,[y/|y|]\right)\right)\Big|_{y=\omega}.
\end{align*}
Then $D^2V_h(r\omega)=H_h(\epsilon\log r,[\omega])$ and $H_{h_0}=\widetilde H_\epsilon$. Since
$\nabla\log|y|=\omega$ at $y=\omega$, a cotangent vector $(s,\zeta)$ with $\zeta\perp\omega$
pulls back to $\nu=\epsilon s\omega+\zeta$. Thus the principal quadratic form satisfies
\[
 DF(H_{h_0}):(\nu\otimes\nu)\geq\lambda|\nu|^2=\lambda(\epsilon^2s^2+|\zeta|^2).
\]
For fixed $\epsilon>0$, we can therefore apply \Cref{prop:analytic}. By compactness, $V_{h_*}$ has bounded
Hessian away from zero and $|DV_{h_*}(x)|\leq C|x|$. As in the proof of \Cref{thm:periodic}, its
extension by zero is a viscosity solution with globally Lipschitz gradient. For $\omega=(1,0)$,
\eqref{eq:two-limits} gives $h_0(0,[\omega])-h_0(\pi,[\omega])=2a/\epsilon$. Taking
$\norm{h_*-h_0}_\infty<a/\epsilon$ keeps these values distinct, so the same two sequences of
radii exclude twice differentiability at zero.
\end{proof}

\medskip

{\small

\noindent\textbf{AI declaration:} Substantial use was made of ChatGPT (OpenAI), both in the
mathematical development of the work and in preparing the manuscript. Its contribution included
the exploration of possible constructions, the derivation and verification of several computations,
the development of arguments entering the proofs, and the articulation of the conceptual ideas
underlying the construction. This manuscript is intended to document the construction and its
proofs, without asserting priority or claiming personal credit for the results.

\medskip

\noindent\textbf{Formalization.} A Lean~4 formalization of the mathematical results, developed using the Mathlib library, is available at \url{https://github.com/Sobral-Aelson/FourDimensions}.

\medskip

\noindent\textbf{Acknowledgments.} I am grateful to those who contributed to the development of this work. In particular, I thank Aelson Sobral for the Lean~4 formalization of the results.
}

\end{document}